\documentclass[11pt,twoside]{article}
\usepackage{amsmath, amsthm, amscd, amsfonts, amssymb, graphicx, color}
\usepackage[bookmarksnumbered, colorlinks]{hyperref} \usepackage{float}
\usepackage{lipsum}
\usepackage{afterpage}
\usepackage[labelfont=bf]{caption}
\usepackage[nottoc,notlof,notlot]{tocbibind} 
\usepackage{tikz}
\usepackage[all]{xy}
\usepackage{tikz-cd}
\usepackage{tikz}
\usetikzlibrary{decorations.text}

\usepackage{lipsum}
\usepackage{fancyhdr}
\newtheorem{theorem}{Theorem}[section]
\newtheorem{lemma}[theorem]{Lemma}
\newtheorem{proposition}[theorem]{Proposition}

\theoremstyle{definition}
\newtheorem{definition}[theorem]{Definition}
\newtheorem{example}[theorem]{Example}

\newtheorem{remark}[theorem]{Remark}

\newcommand{\sub}{\supseteq}

\newcommand{\la}{\lambda}

\newcommand{\ex}{\exists}

\newcommand{\si}{\sigma}

\newcommand{\ov}{\overline}

\newcommand{\cc}{\circ}
\newcommand{\bcup}{\bigcup}
\newcommand{\bcap}{\bigcap}

\def\la {\lambda}
\def\LA {\Lambda}
\def\CT{{\mathcal T}}

\newcommand{\RTA}{\Rightarrow}
\newcommand{\LTA}{\Leftarrow}
\newcommand{\LRTA}{\Leftrightarrow}

\newcommand{\tohi}{\varnothing}

\def\sub {\subseteq}
\def\nsub {\nsubseteq}
\def\subn {\subsetneq}
\def\set {\setminus }
\def\RTA {\Rightarrow }
\def\LTA {\Leftarrow }

\def\CA{{\mathcal A}}
\def\CB{{\mathcal B}}
\def\CC{{\mathcal C}}

\def\CF{{\mathcal F}}
\def\CG{{\mathcal G}}

\def\CO{{\mathcal O}}

\def\CT{{\mathcal T}}

\def\BBN {{\Bbb N}}
\def\BBZ{{\Bbb Z}}

\renewenvironment{proof}{{\bfseries \noindent Proof.}}{~~~~$\square$}
\makeatletter
\def\th@newremark{\th@remark\thm@headfont{\bfseries}}
\makeatletter

\begin{document}
\thispagestyle{plain}
{\noindent Journal of Mathematical Extension \\
Journal Pre-proof}\\
ISSN: 1735-8299\\
URL: http://www.ijmex.com\\
Original Research Paper\\
%	‎\vspace*{9mm}
\begin{center}
	
{\Large \bf 
On Locally Closed Sets and $\ell$-Operator Induced by this Concept\\}

\let\thefootnote\relax\footnote{\scriptsize Received: September 2025; Accepted: November 2026}
	
{\bf A. R. Aliabad}\vspace*{-2mm}\\
\vspace{2mm} {\small  Shahid Chamran University of Ahvaz} \vspace{2mm}
	
{\bf  R. Mohamadian$^*$\let\thefootnote\relax\footnote{$^*$Corresponding Author}}\vspace*{-2mm}\\
\vspace{2mm} {\small  Shahid Chamran University of Ahvaz} \vspace{2mm}
	
{\bf S. Taram}\vspace*{-2mm}\\
\vspace{2mm} {\small  Shahid Chamran University of Ahvaz} \vspace{2mm}
	
\end{center}

\vspace{4mm}

{\footnotesize
\begin{quotation}
{\noindent \bf Abstract.} A subset $A$ of a topological space $X$ is said to be locally closed if it can be expressed  as the intersection of an open set and a closed set in $X$. The collection of all locally closed subsets forms a basis for a topology on $X$, which we denote by $\ell(\CT)$. In this paper, we investigate the  topological relationships between $(X, \CT)$ and $(X, \ell(\CT))$. We study the behavior of locally closed sets under various separation axioms and within special classes of spaces, including locally indiscrete spaces, door spaces, submaximal spaces and Alexandroff spaces. We show, a topological space  is a door space if and only if it is both submaximal and an $(m,lc)$-space (that is, a space in which every locally closed subset is either open or closed). In addition, we examine the properties of the operator ``$\ell$" as a mapping. In particular,  we prove  that the operator  ``$\ell$" distributes over the free union of topologies as well as over finite product. We also prove that if $(X,\CT)$ is a zero-dimensional space, then $(X,\ell(\CT))$ is locally indiscrete. Furthermore, we establish that $(X,\ell(\CT))$ is zero-dimensional for any topology $\CT$ on $X$. Finally, we conclude that $\ell^2(\CT)=\ell^3(\CT)$ holds for every topology $\CT$ on $X$.
\end{quotation}
\begin{quotation}

\end{quotation}}
\section{Introduction}
The concept of locally closed subsets has its origins in  classical general topology. This notion was first introduced by Bourbaki [\ref{bour}] in 1966 and was later studied extensively by Ganster and Reilly [\ref{GR}]. In recent years, there has been considerable interest in locally closed subsets of topological spaces, see [\ref{AA}, \ref{HM}, \ref{IO}, \ref{MN1}, \ref{MN2}]. Not only in topological contexts but also beyond, in pointfree topology, locally closed subsets appear in the definition of the notion of $\zeta$-ideals in [\ref{KMN}], which are used in the construction of the challenging structures known as non-spatial frames.

Locally closed sets play a significant  role in general topology. Notably, they generalize 
both open sets and closed sets. For instance, in a locally compact Hausdorff space, a subset is locally compact if and only if it is a locally closed set.

In parallel, the notion of submaximal spaces was introduced by Hewitt [\ref{H}], who established them as a natural generalization of discrete spaces.  Later, Arhangel'skii and Collins [\ref{AC}] extended this theory,  providing deeper insights into the internal structure and external behavior of submaximal spaces.

Subsequent contributions by researchers such as Birkhoff and Herrlich have further expanded the understanding of locally closed sets, emphasizing their relevance not only in pure topology but also in fields such as algebraic geometry and analysis. For example,  Chevalley's Theorem in algebraic geometry concerns  constructible sets, which are finite unions of locally closed sets.

The topology generated by locally closed subsets has also been studied. The interplay among open, closed, and locally closed sets provides a rich framework for investigating topological spaces, including door spaces,  $T_D$- spaces, and Alexandroff spaces. For further details on $T_D$-spaces, see [\ref{E}].

These historical developments underscore the central role played by locally closed subsets and submaximal spaces in topology.  Submaximal spaces have also been studied in [\ref{ABD}]. Locally closed sets appear in modal logic and algebraic contexts, as discussed in [\ref{BEG}], and have also been examined in the context of $\alpha$-spaces,  see [\ref{GRV}].

Throughout this paper, we consider topological spaces without assuming any separation axioms unless explicitly stated.  The topology of a space is denoted by $\CT$, and $(X, \CT)$ will be abbreviated as $X$ when no confusion is possible. For classical definitions and general results in topology, see [\ref{En}] and [\ref{Wil}].\\ 
Let $(X,\CT)$ be a topological space. Throughout this paper, we use the following notations:
\begin{itemize}
	\item \( \mathcal{O}X \):  the family of all open subsets of $X$.
	\item \(\mathcal{C}X \) or $\mathcal{C}\CT$:  the family of all closed subsets of $X$.
	\item \( \text{cl}_\CT(A) \) (or simply \( \ov{A} \)): the closure of a subset $A \subseteq X$.
	\item \( \text{int}_\CT(A) \) (or simply \( A^\circ \)): the interior of $A$.
	\item \( \text{Fr}_\CT(A) \) (or simply \( \partial A \)): the boundary (frontier) of \( A \).
	\item \( A' \): the set of all accumulation points of \( A \).
	\item \( \mathcal{LC}X \): the family of all locally closed subsets of \( X \).
	\item \( \ell(\CT) \): the topology generated by all locally closed subsets of \( (X, \CT) \).
	\item \( P(X) \): the power set of \( X \). 
	\item $\mathcal{O}_\CT(x)$, (or $\mathcal{O}(x)$ for short): the family $\{U\in\CT:~x\in U\}$.
	\item $R_\CT(a)$: the set $\{b\in X:~\CO_\CT(a)=\CO_\CT(b)\}$.
	\item $k(\CA)$: the intersection $\bcap_{A\in\CA}A$, where $\CA\sub P(X)$.
\end{itemize}
The following definitions will be used:
\begin{itemize}
\item $X$ is door if and only if  $\forall A\subseteq X$, $A\in \mathcal{O}X\cup \mathcal{C}X$.
\item $X$ is a $T_\frac{1}{2}$-space if and only if  $\forall x\in X$, $\{x\}\in \mathcal{O}X\cup \mathcal{C}X$.
\item $X$ is a $T_D$-space if and only if $\forall x\in X$, $\{x\}\in\mathcal{LC}X$.
\item $X$ is  Alexandroff if and only if  every intersection of open sets is open.
\item $X$ is  locally indiscrete if and only if $ \mathcal{O}X\subseteq  \mathcal{C}X$.
\item $X$ is zero-dimensional if and only if it admits a base of clopen sets.
\end{itemize}	
The paper is organized as follows. In Section 2, we investigate fundamental properties of locally indiscrete spaces, Alexandroff spaces, and submaximal spaces, and we introduce definitions and facts needed in subsequent sections. At the beginning of Section 3, we present a diagram of related topological spaces, and the entire section is devoted to explaining this diagram. Finally, Section 4 is dedicated to studying the important properties of the mapping ``$\ell$'', and the topological relations between spaces $(X, \CT)$ and $(X,\ell(\CT))$. For instance, we show that $(X,\ell(\CT))$ is  zero-dimensional for any topology $\CT$ on $X$.
According to [\ref{bour}], a subset $A$ of a topological space $X$ is called locally closed if $A=G\cap F$,
where $G$ is open subset and $F$ is  closed in $X$, or equivalently, $A=U\cap \ov{A}$, for some open subset $U$ in $X$. Clearly, a subset $A$ of a topological space $X$ is closed if and only if for every $x\in X$, there exists $U\in\mathcal{O}_x$ such that $A\cap U$ is closed in $U$. Motivated by this observation, we give the following alternative definition.

\begin{definition}
	A subset \( A \subseteq X \) is said to be \textit{locally closed at a point} \( a \in A \) if for every open neighborhood \( U \in \mathcal{O}_a \), there exists an open set \( W \subseteq U \) containing \( a \) such that \( A \cap W \) is closed in \( W \). If \( A \) is locally closed at each of its points, it is called a \textit{locally closed subset} of \( X \). 
\end{definition}

Although this definition may initially appear different from the classical one, it is straightforward to verify that the two approaches are equivalent.

\section{Some Basic Results}
In this section, we investigate several fundamental properties of different classes of topological spaces.  These results serve as a foundation for deeper investigations in subsequent sections.

\vspace{3mm}
The following proposition illustrates the terminology  ``locally indiscrete."

\begin{proposition}\label{21}
For any topological space $(X,\CT)$, the following statements are equivalent:
	
	(a) $X$ is a locally indiscrete.
	
	(b) Every locally closed subset is both open and closed.
	
	(c)	 For every $x\in X$ and every $U\in\CO_\CT(x)$, there exists an indiscrete subspace $A\in\CO X$ such that $x\in A\sub U$.
	
	(d) For every $x\in X$, there exists an indiscrete subspace $U\in\CO_\CT(x)$.
	
	(e) For every $x\in X$, the component $C_x$ is open and $C_x=\ov{\{x\}}$.
	
	(f) $X$ is a free union of indiscrete topological spaces.
	
	(g) $X$ is an Alexandroff and zero-dimensional space.
	
	(h) $R_\CT(a)\in\CT$ for every $a\in X$.
	
	(i) If for every $a,b\in X$, we define $aRb$ whenever $\CO_\CT(a)=\CO_\CT(b)$, then the quotient space $X/R$ is discrete.
\end{proposition}
\begin{proof}
	(a)$\RTA$(b). Trivial.
	
	(b)$\RTA$(c). Suppose $U\in\CO_\CT(x)$. By (b), every open subset containing $x$ is closed. Taking $A=k(\CO(x))$, we see that  $A$ is an indiscrete subspace of $X$ with $x\in A\sub U$.
	
	(c)$\RTA$(d). Clear.
	
	(d)$\RTA$(e). Assume that $x\in X$. By (d), there exists an indiscrete subspace $U\in\CO_\CT(x)$. It is easy to see that $C_x=U$ is the desired component.
	
	(e)$\RTA$(f). By (e), $C_x$ is a clopen indiscrete subspace of $X$, giving the desired decomposition.
	
	(f)$\RTA$(g). Clear.
	
	(g)$\RTA$(h). Suppose  $a\in X$. By (g), $k(\CO_\CT(a))\in\CT$. Clearly, $R_\CT(a)\sub k(\CO_\CT(a))$. To prove the reverse inclusion, suppose $x\in k(\CO_\CT(a))\sub R_\CT(a)$. 
	Since $X$ is zero-dimensional, there exist $U,V\in\CT$ such that $a\in U$, $x\in V\sub k(\CO_\CT(a))$, and $U\cap V=\tohi$. This contradicts the fact that $x\in k(\CO_\CT(a))$, which implies that $x\in U\cap V$.
	
	(h)$\RTA$(i). Let  $P:X\to X/R$ be the quotient map induced by the relation $R$ with $P(x)=[x]=R_\CT(x)$ for every $x\in X$. Now, suppose that $[a]$ is an arbitrary element of $X/R$. By hypothesis, $P^{-1}\{[a]\}=R_\CT(a)\in\CT$ and so $\{[a]\}$ is open in $X/R$. Therefore, $X/R$ is a discrete space.
	
	(i)$\RTA$(a). Let  $P:X\to X/R$ be the quotient map induced by the relation $R$. Suppose  $U\in\CT$. By hypothesis, $P(U)$ is  closed in $X/R$, so $U=P^{-1}P(U)$ is closed in $X$. Thus, every open set is closed. 
\end{proof}

\begin{proposition}\label{22}
	For every topological space $X$, the following statements are equivalent:
	
	(a) $X$ is an Alexandroff space.
	
	(b) Every point $x\in X$ has a least open neighborhood containing it.
	
	(c) $X$ has the smallest open base.
	
	(d) $X$ has the smallest base for the family of closed sets.
	
	(e) For every family $\{A_i\}_{i\in I}$ of subsets of $X$,  $\ov{\bcup_{i\in I}A_i}=\bcup_{i\in I}\ov{A_i}$.
	
	(f) For every family $\{A_i\}_{i\in I}$ of subsets of $X$,  $(\bcap_{i\in I}A_i)^\cc=\bcap_{i\in I}A_i^\cc$.
\end{proposition}
\begin{proof}
	Clear.
\end{proof}\\

A space \( X \) is said to be \textit{submaximal} if every subset of \( X \) is locally closed. The following theorem provides several characterizations (see [Theorem 1.2, \ref{AC}] and [Proposition 1.1, \ref{ABK}]).

\begin{proposition}\label{23}
	For every topological space $X$, the following statements are equivalent:
	
	(a) $X$ is a submaximal space.
	
	(b) Every dense subset of $X$ is open.
	
	(c) Every subset $A$ of $X$, with $int(A)=\emptyset$	is closed.
	
	(d) Every subset $A$ of $X$, with $int(A)=\emptyset$	is closed and discrete.
	
	(e) $\ov{A}\set A$ is closed for every subset $A$ of $X$.
	
	(f) $\ov{A}\set A$ is closed and  discrete for every subset $A$ of $X$.
	
	(g) $\partial A$ is discrete for every subset $A$ of $X$.
	
	(h) For every $A\sub X$, if $int(A)=\emptyset$, then $A^\prime=\emptyset$.
	
	(i) $A'=(int(A))'$ for every subset $A$ of $X$.
\end{proposition}

Additional characterizations of submaximal spaces are explored in [\ref{D}].
Let $(X,\CT)$ be a topological space. Recall that the collection of all locally closed subsets of $X$ forms a base for a topology on $X$, denoted by $\ell(\CT)$.  In the  follows, we examine some elementary topological connections between $(X,\CT)$ and $(X,\ell(\CT))$. 

\begin{remark}\label{24}
	From [\ref{RM}], we have the following obvious facts.
	
	(a) $\CT=\ell(\CT)$ if and  only if $(X, \CT)$ is  locally indiscrete.
	
	(b) $(X,\CT)$ is indiscrete  if and only if $(X,\ell(\CT))$ is  indiscrete; if and only if $(X,\ell(\CT))$ is connected.
	
	(c) $(X,\CT)$ is a $T_0$-space if and only if $(X,\ell(\CT))$ is a $T_0$-space.
	
	(d) $(X,\CT)$ is a $T_D$-space if and only if $(X,\ell(\CT))$ is discrete.
	
\end{remark}

\begin{remark}
	a) Let $(X,\CT)$ be an Alexandroff space. Then every intersection of locally closed sets is locally closed.\\
	b) If  $(X,\CT)$ is Alexandroff, then $(X,\ell(\CT))$ is Alexandroff. The converse is false. For example, if $(X,\CT)$ is a $T_1$-space with at least one limit point, then $(X,\ell(\CT))$ is discrete and therefore  Alexandroff, but $(X,\CT)$ is  clearly not Alexandroff.
\end{remark}

The following definitions are inspired by [\ref{AlHa}].

\begin{definition}\label{29}
	Let $X$ be a topological space and $a\in X$.
	
	(a)  $X$ is $T_0$ at $a$ if for every $b\in X\set\{a\}$, $\CO(a)\neq \CO(b)$.
	
	(b)  $X$ is $T_0$ of type 1 at $a$ if for every $b\in X\set\{a\}$, $\CO(a)\nsub \CO(b)$.
	
	(c)  $X$ is $T_0$ of type 2 at $a$ if for every $b\in X\set\{a\}$, $\CO(b)\nsub \CO(a)$.
	
	(d) $X$ is $T_1$ at $a$ if for every $b\in X\set\{a\}$, both $\CO(a)\nsub \CO(b)$ and $\CO(b)\nsub \CO(a)$.
	
	(e) $X$ is quasi $T_1$ if for every $a\in X$ and every $a\neq b\in\ov{\{a\}}$, we have $\ov{\{b\}}=\{b\}$.
\end{definition}

Let $a, b\in X$. Then it is clear that  $\CO(a)\sub\CO(b)$ if and only if $a\in \ov{\{b\}}$. 

\vspace{3mm}
The proof of the following proposition is straightforward.

\begin{proposition}\label{26}
	Suppose that $X$ is a topological space and $a\in X$. The following statements hold:
	
	(a) $X$ is $T_0$ of type 1 at $a\in X$ if and only if $a\notin\ov{\{b\}}$ for every $b\in X\set\{a\}$.
	
	(b) $X$ is $T_0$ of type 2 at $a\in X$ if and only if $\ov{\{a\}}=\{a\}$.
	
	(c) $X$ is $T_1$ at $a\in X$ if and only if it is $T_0$ both of type 1 and type 2 at $a$.
\end{proposition}

\begin{definition} Let $X$ be a topological space. Subsets $A,B\sub X$ are called a symmetric pair of locally closed subsets if there exists $U,V\in\CO X$ such that $A=U\cap V^c$ and $B=V\cap U^c$.
\end{definition}

Proposition \ref{26} shows that the pointwise notions of  $T_0$ of type 1 and $T_0$ of type 2 represent separation axioms intermediate between $T_0$ and $T_1$; further such axioms can be found in [\ref{AT}]. However, the following proposition shows that if either $T_0$ of type 1 or $T_0$ of type 2 holds at every point, then the space is  $T_1$.

\begin{proposition}\label{28}
	For a topological space  $X$, the following are equivalent:
	
	(a) $X$ is a $T_1$-space.
	
	(b) $X$ is $T_0$ of type 1 at every point $a\in X$.
	
	(c) $X$ is $T_0$ of type 2 at every point $a\in X$.
	
	(d) Any two distinct points of $X$ are separated by a symmetric pair of locally closed subsets.
\end{proposition}
\begin{proof}
	The implications (a) $\RTA$ (b) $\RTA$ (c) $\RTA$ (a) are clear.
	
	(a) $\RTA$ (d). Let $x,y\in X$ be distinct. Set $U=X\set\{y\}$ and $V=X\set\{x\}$. Since $X$ is  $T_1$, $U,V\in\CO X$. Then, $\{U\cap V^c,~V\cap U^c\}=\{x,y\}$  a symmetric pair separates $x$ and $y$.
	
	(d) $\RTA$ (a). Suppose that $x,y\in X$ are distinct.  By hypothesis, there exist a symmetric pair $\{U\cap V^c,~V\cap U^c\}$ with $x\in U\cap V^c$ and $y\in V\cap U^c$. This proves  the space is $T_1$.
\end{proof}

\begin{proposition}\label{661}
	Let $(X,\CT)$ is a topological space and $a\in X$. The following statements hold:
	
	(a) $X$ is $T_0$ at $a\in X$ if and only if 
	$\ov{\{a\}}\cap k(\CO(a))=\{a\}$.
	
	(b) $X$ is a $T_0$-space if and only if $\ov{\{a\}}\cap k(\CO(a))=\{a\}$ for every $a\in X$.
	
	(c) If $X$ is $T_0$ at $a\in X$, then $X$ is $T_1$ at $a$ if and only if 	$\ov{\{a\}}=k(\CO(a))$.
	
	(d) If $X$ is a $T_0$-space, then $X$ is $T_1$ if and only if $\ov{\{a\}}\sub k(\CO(a))$ for every 	$a\in X$.
	
	(e) $X$ is quasi $T_1$ if and only if for every $a\in X$ either $k(\CO(a))=\{a\}$ or $\ov{\{a\}}=\{a\}$.
\end{proposition}
\begin{proof}
Trivial.
\end{proof}

\section{Locally Closed and some Related Topological Spaces}
This section is devoted to examining the connections between locally closed sets and several well-established classes of topological spaces. We consider implications among spaces such as discrete, door, submaximal, $T_D$, Alexandroff, and others. To this end, we present a diagram of related spaces and explain it by constructing examples and proving new results.
It is clear that every open subset and every closed subset of a topological space is locally closed.  Hence, the following definition seems natural.
\begin{definition}
A space \( X \) is called an $(m,lc)$-space (i.e., minimal locally closed) if every locally closed subset of \( X \) is either open or closed, that is, \( \mathcal{LC} X \)=\( \CO X \cup  \CC X \). 
\end{definition}

Note that every quasi $T_1$-space (respectively, $T_{\frac{1}{2}}$-space,  door space) is a $T_0$-space  (respectively, $T_D$-space, submaximal space). In what follows, we show that the converse of these implications holds if the space is an $(m,lc)$-space.

For convenience, we number the following spaces:  (1) discrete, (2) door, (3) submaximal, (4) $T_{\frac{1}{2}}$, (5) $T_D$, (6) $T_0$, (7) $(m,lc)$-space, (8) locally indiscrete, (9) Alexandroff, (10) cofinite, (11) $T_1$ and (12) quasi $T_1$. We aim to prove the conclusions shown in the diagram below.\\

{\small \begin{tikzpicture}
	\node (1) at (-3,-6) {\textrm{1}};
	\node (2) at (-1.5,-6) {\textrm{2}};
	\node (3) at (1.5,-6) {\textrm{3}};
	\node (4) at (3,-6) {\textrm{4}};
	\node (5) at (4.5,-6) {\textrm{5}};
	\node (6) at (6,-6) {\textrm{6}};
	\node (7) at (0,-6.5) {\textrm{7}};
	\node (8) at (-3,-7.5) {\textrm{8}};
	\node (9) at (-3,-4.5) {\textrm{9}};
	\node (10) at (-1,-7.5) {\textrm{10}};
	\node (11) at (0.5,-7.5) {\textrm{11}};
	\node (12) at (2,-7.5) {\textrm{12}};
	\node (13) at (-4.5,-7.5) {\textrm{8}};
	\node (14) at (-4.5,-4.5) {\textrm{9}};
	
	\node (65) at (0,-4.9) {\textrm{$+T_0$}};
	
	\node (21) at (-3.2,-6) {\textrm{}};
	\node (27) at (-3.2,-4.5) {\textrm{}};
	\node (28) at (-3.2,-7.5) {\textrm{}};
	
	\node (74) at (-3.5,-5.3) {\textrm{$T_1+$}};
	
	\node (81) at (-3.5,-6.7) {\textrm{$T_0+$}};
	
	\node (25) at (3,-6.2) {\textrm{}};
	\node (610) at (1.2,-6.8) {\textrm{$+T_0$}};

	\draw [->,thick,postaction={decorate,decoration={text along path,text align=center,text={|\sffamily\myshift|}}}]      (1) to  (9);
	\def\myshift#1{\raisebox{1ex}}
	\draw [->,thick,postaction={decorate,decoration={text along path,text align=center,text={|\sffamily\myshift|}}}]      (1) to  (2);
	\def\myshift#1{\raisebox{1ex}}
	\draw [->,thick,postaction={decorate,decoration={text along path,text align=center,text={|\sffamily\myshift|}}}]      (1) to  (8);
	\def\myshift#1{\raisebox{1ex}}
	\draw [->,thick,postaction={decorate,decoration={text along path,text align=center,text={|\sffamily\myshift|}}}]      (8) to  (7);
	\def\myshift#1{\raisebox{1ex}}
	\draw [->,thick,postaction={decorate,decoration={text along path,text align=center,text={|\sffamily\myshift|}}}]      (27) to  (21);
	\def\myshift#1{\raisebox{1ex}}
	\draw [->,thick,postaction={decorate,decoration={text along path,text align=center,text={|\sffamily\myshift|}}}]      (28) to  (21);
	\def\myshift#1{\raisebox{1ex}}
	\draw [->,thick,postaction={decorate,decoration={text along path,text align=center,text={|\sffamily\myshift|}}}]      (2) to  (3);
	\def\myshift#1{\raisebox{1ex}}
	
	\draw [->,thick,postaction={decorate,decoration={text along path,text align=center,text={|\sffamily\myshift|}}}]      (2) to  (7);
	\def\myshift#1{\raisebox{1ex}}
	\draw [->,thick,postaction={decorate,decoration={text along path,text align=center,text={|\sffamily\myshift|}}}]      (3) to  (4);
	\def\myshift#1{\raisebox{1ex}}
	\draw [->,thick,postaction={decorate,decoration={text along path,text align=center,text={|\sffamily\myshift|}}}]      (4) to  (5);
	\def\myshift#1{\raisebox{1ex}}
	\draw [->,thick,postaction={decorate,decoration={text along path,text align=center,text={|\sffamily\myshift|}}}]      (5) to  (6);
	\def\myshift#1{\raisebox{1ex}}
	\draw [->,thick,postaction={decorate,decoration={text along path,text align=center,text={|\sffamily\myshift|}}}]      (9) to  (5);
	\def\myshift#1{\raisebox{1ex}}
	\draw [->,thick,postaction={decorate,decoration={text along path,text align=center,text={|\sffamily\myshift|}}}]      (10) to  (7);
	\def\myshift#1{\raisebox{1ex}}
	\draw [->,thick,postaction={decorate,decoration={text along path,text align=center,text={|\sffamily\myshift|}}}]      (7) to  (12);
	\def\myshift#1{\raisebox{1ex}}
	\draw [->,thick,postaction={decorate,decoration={text along path,text align=center,text={|\sffamily\myshift|}}}]      (10) to  (11);
	\def\myshift#1{\raisebox{1ex}}
	\draw [->,thick,postaction={decorate,decoration={text along path,text align=center,text={|\sffamily\myshift|}}}]      (11) to  (12);
	\def\myshift#1{\raisebox{1ex}}
	\draw [->,thick,postaction={decorate,decoration={text along path,text align=center,text={|\sffamily\myshift|}}}]      (13) to  (14);
	\def\myshift#1{\raisebox{1ex}}
	\draw [->,thick,postaction={decorate,decoration={text along path,text align=center,text={|\sffamily\myshift|}}}]      (12) to  (6);
	\def\myshift#1{\raisebox{1ex}}
	\end{tikzpicture}}

\vspace{3mm}
Note that, arrows indicate implications; one-way arrows denote non-reversible implications.
\begin{proposition}
	For a locally indiscrete space $X$, the following statements hold:
	
	(a) $X$ is Alexandroff.
	
	(b) $X$ is an $(m,lc)$-space.
	
	(c) If $X$ is $T_0$, then $X$ is discrete.  
\end{proposition}
\begin{proof}
	(a). Clear.
	
	(b). Clear, since  $\CO X=\CC X= \mathcal{LC} X$.
	
	(c). Let $a,b\in X$ be distinct. By hypothesis, there exists  $U\in\CO X$ such that, say, $a\in U$ and $b\notin U$. Since $X$ is locally indiscrete, $U$ is clopen. Thus $U^c\in\CO(b)$ and $a\notin U^c$. Therefore, $X$ is a $T_1$-space and so every singleton  is closed and thus  open. 
\end{proof}\\

Based on  the above proposition, in short, we have $(8)\to (9)$, $(8)\to (7)$ and $(8)+T_0\to (1)$.

\vspace{3mm}
It is important to note that an Alexandroff space is neither necessarily a $T_D$-space, nor is the converse true.  That is, $(9)\not\to (5)$ and $(5)\not\to (9)$. As established in Lemma 2.5 in [\ref{RM}] every  Alexandroff $T_0$-space is a $T_D$-space. However, the converse fails  even if $X$ is a $T_4$-space (in fact, by the same lemma, we have $(9)+T_0\to (5)$ and $(9)+T_1\to (1)$).

The following example shows that an Alexandroff $T_0$-space is not necessarily a $T_{\frac{1}{2}}$-space (i.e., $(9)+T_0\not\to (4)$). Also, this example shows that an Alexandroff $T_0$-space is not necessarily a locally indiscrete space (i.e., $(9)+T_0\not\to (8)$).

\begin{example}
	Assume that $R$ is a ring and $X=Spec(R)$ equipped with reverse Zariski topology; i.e., the topology induced by $$\{h(I):~I~\mbox{is an ideal of}~ R\},$$ where $h(I)=\{P\in X:~I\sub P\}$. Clearly, $X$ is an Alexandroff $T_0$-space. It is easy to see that for every $P\in X$ we have $\ov{\{P\}}=\{Q\in X:~Q\sub P\}$. Thus if we select $R$ such that there exists $P_1,P_2,P_3\in X$ with $P_1\subn P_2\subn P_3$, then $X$ is not $T_{\frac{1}{2}}$-space, since $\{P_2\}$ is neither closed nor open  in $X$. 
\end{example}	

It is easily seen that a discrete space is a door space, a door space is submaximal, a submaximal space is a $T_\frac{1}{2}$-space, a $T_\frac{1}{2}$-space is a $T_D$-space and a $T_D$-space is a $T_0$-space; i.e., $(1)\to (2)\to (3)\to (4) 
\to (5)\to (6)$.
But, clearly, $(6)\not\to (5)$ and $(2)\not\to (1)$ and in addition, the following examples show that $(5)\not\to (4)\not\to (3)\not\to (2)$.

\begin{example}\label{34}
	
	(a) For $(5)\not\to (4)$, see [Example 2.9, \ref{RM}]. 
	
	(b) Every $T_1$-space is a $T_\frac{1}{2}$ but, clearly, any $T_1$- space is not necessarily a submaximal space; i.e., $(11)\to (4)$ and $(11)\not\to  (3)$.
	
	(c) Suppose that  $X=D\cup\{\sigma_1,\sigma_2\}$, $\CF_1$ and $\CF_2$ are two free filters on $D$ that are not ultrafilters and moreover there are $F_1\in\CF_1$ and $F_2\in\CF_2$ such that $F_1\cap F_2=\tohi$. Define 
	$$\CB_1=\{A\cup\{\sigma_1\}:~ A\in\CF_1\}~~,~~\CB_2=\{A\cup\{\sigma_2\}:~ A\in\CF_2\}~~,$$
	$$\CB_3=\{A\cup\{\sigma_1,\sigma_2\}:~ A\in\CF_1\cap\CF_2\}~~,~~\CO X=P(D)\cup\CB_1\cup\CB_2\cup\CB_3.$$
	Clearly, $(X,\CO X)$ is a submaximal Hausdorff space. We claim that $X$ is not a door space. To see this,  
	suppose that $\CG_1$ is an ultrafilter on $D$ containing $\CF_1$ and $A\in\CG_1\set\CF_1$. Put $B=W\cup\{\sigma_1\}$, where $W=A\cup F_2$. It suffices to show that $B$ is neither closed nor open subset. Clearly,
	$$W\cap F_1=A\cap W\sub A\notin\CF_1~~\RTA~~W\cap F_1\notin\CF_1~~\RTA~~W\notin\CF_1.$$
	Therefore, $B=W\cup\{\sigma_1\}\notin\CO X$. On the other hand, $W\in\CF_2$ and so $B\cap V\neq\tohi$ for every $V\in\CO(\sigma_2)$. Thus, $\sigma_2\in\ov{B}$ and so $B$ is not a closed subset of $X$. Therefore, $(3)+T_2\not\to (2)$.
\end{example}

The following examples show that neither submaximal space nor $(m,lc)$-space implies the other; in fact, $(3)+T_0\not\to (7)$ and $(7)+T_0\not\to (3)$.

\begin{example}\label{35}
	(a) Let $X=\BBZ$, and let $\CB=\{\{n\},\{-n,n\}:~n\in\BBN\}\cup\{0\}$. The topology generated by $\CB$, is $T_0$ and  submaximal.  But $X$ is  not an $(m,lc)$-space. To see this, if we take $U=\{-1,1,2\}$ and $V=\BBZ\set\{-1,-2,2\}$, then the set $A=U\cap V^c=\{-1,2\}$ is a locally closed set which is neither closed nor open. In addition, another example can be given whose corresponding space is Hausdorff. For this purpose, consider part (c) of  Example \ref{34}, then $X$ is submaximal Hausdorff space that is not a door space and by Proposition \ref{36} it is not an $(m,lc)$-space.
	
	(b) Let $X$ be an infinite set and fix $\si\in X$. Define
	$$\CO X=\{A\sub X:~\si\in A,~X\set A~\text{is a finite subset}\}\cup\{\tohi\}.$$
	It is easily seen that $\CO X$ is a topology on $X$ and $X$ is  $T_0$, and also $F\subn X$ is a closed subset if and only if $F$‌ is a finite subset of $X\set\{\si\}$. Now, suppose that $U,V\in\CO X$. If one of these two open sets is empty, then $U\cap V^c\in\CO X$. Hence, assume that $\tohi\neq U,V\in\CO X$. Therefore, $U\cap V^c$ is a finite subset of $X\set\{\si\}$ and so it is closed in $X$. Thus, $X$ is an $(m,lc)$-space and $T_0$. But $X$ is not even a $T_D$-space; since $\{\sigma\}$ is not a locally closed subset.
\end{example}
The connection between submaximal spaces and door compactifications is further explained in [\ref{BDE}].

\begin{proposition}\label{36}
	A topological space $X$ is a door space if and only if it is submaximal and $(m,lc)$-space; i.e.,  $(2)\LRTA(3)+(7)$.
\end{proposition}
\begin{proof}
	$(\RTA)$. Assume that $X$ is a door space. Thus, $P(X)=\CO X\cup\CC X$ and since $\CO X\cup\CC X\sub\mathcal{LC} X\sub P(X)$, it follows that $\CO X\cup\CC X=\mathcal{LC} X=P(X)$. Hence, $X$ is submaximal and $(m,lc)$-space.
	
	$(\LTA)$. Since $X$ is submaximal,  $P(X)=\mathcal{LC} X$. Since $X$ is an $(m,lc)$-space,  $\mathcal{LC} X=\CO X\cup\CC X$. Therefore, $P(X)=\CO X\cup\CC X$; so $X$ is door.
\end{proof}\\

Generalizations of door and submaximal spaces, including $F$-door spaces, are studied in [\ref{DLT}]. If the space is both a $T_i$ and an $(m,lc)$-space, we write for convenience $T_i-(m,lc)$-space.

\begin{proposition}
	Let $X$ be a  $T_0-(m,lc)$-space with $\{a\}'$ is finite  for every $a\in X$. Then $X$ is a $T_{\frac{1}{2}}$-space.
\end{proposition}
\begin{proof}
	Suppose that $a\in X$. If $\{a\}$ is closed, then we are done. Otherwise, $\{a\}'$ is a non empty finite subset. Hence, there exist some points $x_1,\cdots,x_n\in X$, distinct from $a$, such that $\{a\}'=\{x_1,\cdots,x_n\}$. Since $X$ is $T_0$ and $x_i\in\{a\}'$ for every $0\leq i\leq n$, it follows that there exists a $U_i\in\CO(a)$ with $U_i\cap \{x_i\}=\tohi$ for each $0\leq i\leq n$. Let $U=\bcap_{i=1}^nU_i$. Then $U\in\CO(a)$ and $U\cap\{a\}'=\tohi$ so $\ov{\{a\}}\cap U=\{a\}$. Thus $\{a\}$ is  locally closed. Since $X$ is an $(m,lc)$-space and $\{a\}$ is not closed, it must be open.
\end{proof}\\

The following example shows that the finiteness condition cannot be omitted.
\begin{proposition}
	An $(m,lc)$-space is a $T_{\frac{1}{2}}$-space if and only if it is a $T_D$-space.
\end{proposition}
\begin{proof}
	It is clear.
\end{proof}

\begin{example}\label{39}
	Suppose that $\CF$ is a free filter on $X$ and $\si\in X$. Define $\CO X=\{F\in\CF:~\si\in F\}\cup\{\emptyset\}$. It is clear that $X$ is a $T_0$-space. We show that $X$ is an $(m,lc)$-space. Let $U,V\in\CO X$. If $U=\tohi$ or $V=\tohi$, then $U\cap V^c$ is open in $X$. Otherwise, there exist $F,H\in\CF$ such that $\si\in F\cap H$, $U=F $ and $V=H$. Hence, $(U\cap V^c)^c=F^c\cup H\in\CO X$. Therefore, $U\cap V^c$ closed in $X$. Now, we show that $X$ is not $T_{\frac{1}{2}}$. To see this, by the above proposition, it is enough to show that $X$ is not a $T_D$-space. Assume that $U,V\in\CO X$. Clearly if $U=\tohi$ or $V=\tohi$, then $U\cap V^c\neq\{\si\}$. Otherwise, $F,H\in\CF$ exist such that $\si\in F\cap H$, $U=F $ and $V=H$. Hence, $\si\notin U\cap V^c$ and consequently $U\cap V^c\neq\{\si\}$. Thus, $\{\si\}$ is not locally closed and so $X$ is not a $T_D$-space.
\end{example}

Obviously, every indiscrete space is an $(m,lc)$-space and so an $(m,lc)$-space
is not necessarily $T_0$.

\begin{example}
	Suppose that $X=\{a,b\}$ and $\CO X=\{\tohi,\{a\},X\}$. Then $X$ is a 
	$T_{\frac{1}{2}}-(m,lc)$-space; but $X$ is not $T_1$. Thus, $(7)+(4)\not\to (11)$
\end{example}

\begin{proposition}\label{310}
	Let $(X,\CT)$ be a topological space. The following statements hold:
	
	(a) If $X$ is cofinite space, then it is a $T_1-(m,lc)$-space. In short, $(10)\to (7)+(11)$.
	
	(b) A $T_0-(m,lc)$-space need not be $T_1$; i.e., $(7)+T_0\not\to (11)$.
	
	(c) If $X$ is a $T_0-(m,lc)$-space, then it is a quasi $T_1$-space; i.e., $(7)+T_0\to (12)$.
\end{proposition}
\begin{proof}
	(a). Assume that $A\in \mathcal{LC} X$. Thus, there exist $U,V\in\CO X$ such that $A=U\cap V^c$. If $V^c=X$, then $A=U\in\CO X$; otherwise $V^c$ is a finite subset and so $A$ is closed.
	
	(b). Follows from Example \ref{39}.
	
	(c). Let $a\in X$ and $a\neq b\in\ov{\{a\}}$. We must prove $\ov{\{b\}}=\{b\}$. Let $V\in\CO X$ be such that $\ov{\{b\}}\cap V$ is a non-empty open set. Therefore, $\ov{\{b\}}\cap V\cap\{a\}\neq\tohi$ and so $a\in\ov{\{b\}}$. Since $X$ is $T_0$, it follows that $a=b$ and this a contradiction. Therefore, since $X$ is a $(m,lc)$-space,  $\ov{\{b\}}\cap V$ is closed for every $V\in\CO(b)$. Hence, $\ov{\{b\}}\sub k(\CO(b))$ and by Proposition \ref{661}, it follows that $X$ is $T_1$ at point $b$ and so $\ov{\{b\}}=\{b\}$.
\end{proof}\\

It is easy to see that $(10)\to (11)\to (12)\to (6)$ and $(6)\not\to (12)\not\to (11)\not\to (10)$. Also, clearly, there are many examples of $T_1$-space that are not $(m,lc)$-spaces; i.e., $(11)\not\to(7)$.

In the following two examples, we show that an Alexandroff quasi-$T_1$ door space need not be a $T_1$-space, and a quasi-$T_1$ space need not be a $T_D$-space; i.e., $(9)+(12)+(2)\not\to(11)$ and $(12)\not\to(5)$.

\begin{example}\label{312}
	(a). Suppose that $X$ is a set with $|X|>1$ and $\si\in X$. Put
	$$\CT=\{A\sub X:~\si\in A\}\cup\{\tohi\}.$$
	Clearly, $(X,\CT)$ is an Alexandroff topological space which is not $T_1$, and for every $A\sub X$, if $\si\in A$, then $A$ is open; otherwise $A$ is closed. Thus, $X$ is a door space. On the other hand, for every $a\neq b\in\ov{\{a\}}$, we have $\ov{\{b\}}=\{b\}$ (note that $\ov{\{a\}}=\{a\}$ for every $a\neq\si$). Hence, $X$ is a quasi $T_1$-space.
	
	(b). Consider $X$ as topological space given in Example \ref{39}; i.e., $\CO X=\{F\in\CF:~\si\in F\}\cup\{\tohi\}$ where $\si\in X$ and $\CF$ is a free filter. Clearly, for every $a\neq b\in\ov{\{a\}}$, we have $\ov{\{b\}}=\{b\}$, since $\ov{\{a\}}=\{a\}$ for every $a\neq\si$. Hence, $X$ is a quasi $T_1$-space. On the contrary, suppose that $\{\si\}$ is locally closed. Thus, there exists $U\in\CO X$ such that $\{\si\}=U\cap\ov{\{\si\}}=U\cap X=U$; i.e., $\{\si\}\in\CO X$ and this is a contradiction. Therefore, $X$ is not a $T_D$-space.
\end{example}

%\vspace{3mm}
Finally, to complete the diagram at the beginning of this section, we need to add the following:

(a) Clearly, any locally indiscrete space is not necessarily a $T_0$-space; i.e., $(8)\not\to (6)$.

(b) Since $(9)+T_0\not\to (1)$, it follows that $(9)+T_0\not\to (8)$.

(c) $(8)\not\to (2)\not\to (8)$.

\section{On the $\ell$-Mapping }
In this section, we investigate the behavior of ``$\ell$'' as an operator on topologies. We examine whether ``$\ell$'' distributes over joins, intersections, free unions, and products of topologies. We also prove that $\ell^2(\CT)=\ell^3(\CT)$ for every topology $\CT$ on $X$. First, we show that $(X,\ell(\CT))$ is always  zero-dimensional.

\begin{proposition}\label{49}
For any topology $\CT$ on $X$, $(X,\ell(\CT))$ is  zero-dimensional. 
\end{proposition}
\begin{proof}
Let $\CB$ be the family of clopen subset of $(X,\ell(\CT))$. Since $\CO X, \CC X\sub\mathcal{LC} X \sub\ell(\CT)$, we have $\CO X, \CC X\sub\CB$ and so $\mathcal{LC} X\sub\CB$. Hence $(X,\ell(\CT))$ is zero-dimensional.
\end{proof}\\

By  Proposition \ref{49} and part (g) of Proposition \ref{21}, $(X,\ell(\CT))$ is  Alexandroff if and only if it is  locally indiscrete.

Let $\{\CT_i:i\in I\}$ be a family of topologies on $X$. It is clear that  $\bigvee_{i\in I}\ell(\CT_i)\subseteq \ell (\bigvee_{i\in I}\CT_i)$. The following example shows that the reverse  inclusion may fail, even for a  countable chain. Recall that a subset $A$ of poset $X$ is said to be directed (up-directed) if for every $a,b\in A$, there exists $c\in A$ such that $a,b\leq c$. First, we need the following lemma.

\begin{lemma}
	Let $\{\CT_i:i\in I\}$ be a directed family of topologies on $X$. Then $\bigvee_{i\in I}\CT_i=\{\bigcup_{i\in I}U_i:~U_i\in \CT_i\}.$
\end{lemma}
\begin{proof}
	It is straightforward.
\end{proof}

\begin{example}\label{E43}
	Let $X$ be an infinite set and $A=\{a_n\in X: n\in\Bbb N\}$ be a proper infinite countable subset of $X$. Suppose that $A_n=\{a_1,\cdots,a_n\}$ for any $n\in\Bbb N$. It is clear that $\CT_n=P(A_n)\cup\{\emptyset, X\}$ is a topology on $X$, for any $n\in\Bbb N$. 
	One can easily see that $\ell(\CT_n)=\{B_1\cap B_2^c:~B_1, B_2\subseteq A_n\}\cup\{\emptyset, X\}=P(A_n)\cup (P(A_n))^c\cup\{\emptyset, X\}$ for any $n\in\Bbb N$. This implies that $\bigvee_{n\in\Bbb N}\ell(\CT_n)=P(A)\cup\{B^c:~\ex n\in\Bbb N, ~ B\subseteq A_n\}\cup\{\emptyset, X\}$. On the other hand we have  $\bigvee_{n\in\Bbb N}\CT_n=P(A)\cup\{\emptyset, X\}$. From this, we deduce that $\ell(\bigvee_{n\in\Bbb N}\CT_n)=P(A)\cup\{X\setminus B:B\subseteq A\}$. It is now clear that $\ell(\bigvee_{n\in\Bbb N}\CT_n)\nsubseteq \bigvee_{n\in\Bbb N}\ell(\CT_n)$. 
\end{example}

\begin{remark}
	Let $\{(X_\lambda,\CT_\lambda):\lambda\in\Lambda\}$ be  pairwise disjoint topological spaces, and let $(X,\CT)$ be  their a free  union. Then we denote $X=\oplus_{\la\in\LA} X_\lambda$ and $\CT=\oplus_{\la\in\LA}\CT_\lambda$. 
\end{remark}

\begin{lemma}\label{46}
 With the notation above,  $\ell(\CT)=\oplus_{\la\in\LA} \ell(\CT_\lambda)$.
\end{lemma}
\begin{proof}
	Straightforward.
\end{proof}\\

We now investigate whether the mapping ``$\ell$" distributes over meets and joins. First we show that $\ell(\CT_1\vee\CT_2)=\ell(\CT_1)\vee\ell(\CT_2).$ 

\begin{proposition}
Let $\mathcal{T}_1$ and $\mathcal{T}_2$ be topologies on $X$. Then
$\ell(\mathcal{T}_1\vee\mathcal{T}_2)=\ell(\mathcal{T}_1)\vee\ell(\mathcal{T}_2).$
Consequently, $\ell$ distributes over all finite joins.	
\end{proposition}
\begin{proof}
Put $\mathcal{T}=\mathcal{T}_1\vee\mathcal{T}_2$. Since
$\mathcal{T}_i\subseteq\mathcal{T}$, $(i=1,2)$, every locally closed subset of
$(X,\mathcal{T}_i)$ is locally closed in $(X,\mathcal{T})$. Hence
$\ell(\mathcal{T}_1)\vee\ell(\mathcal{T}_2)\subseteq\ell(\mathcal{T})$.
For the reverse inclusion, let $x\in W\cap F$, where $W$ is open and $F$ is
closed in $(X,\mathcal{T})$. There exist $U_i\in\mathcal{T}_i$  such
that $x\in U_1\cap U_2\subseteq W$. Let
$H_i=U_i\cap\operatorname{cl}_{\mathcal{T}_i}\{x\}$. Then $H_i$ is locally
closed in $(X,\mathcal{T}_i)$ and $x\in H_1\cap H_2$. It suffices to show that
$H_1\cap H_2\subseteq W\cap F$.
Let $y\in H_1\cap H_2$. Clearly, $y\in U_1\cap U_2\subseteq W$. Now let
$V_1\cap V_2$ be a basic open neighborhood of $y$ in $(X,\mathcal{T})$, where
$V_i\in\mathcal{T}_i$. Since $y\in\operatorname{cl}_{\mathcal{T}_i}\{x\}$, we infer that
$x\in V_i$ for $i=1,2$, and so $x\in V_1\cap V_2$. Therefore
$y\in\operatorname{cl}_{\mathcal{T}}\{x\}\subseteq F$. This proves the equality. 	
\end{proof}\\

The distributive property fails for infinite families of topologies on $X$, even when the family is totally ordered by inclusion, see Example \ref{E43}. In the case of meets the following example shows that $\ell(\CT_1\wedge\CT_2)$ and $\ell(\CT_1)\wedge\ell(\CT_2)$ can be very far apart.

 \begin{example}
 Let $X=\{a,b\}$, $\CT_1=\{\emptyset,\{a\}, X\}$ and $\CT_2=\{\emptyset,\{b\}, X\}$. Then $\CT_1\wedge\CT_2=\CT_1\cap\CT_2=\{\emptyset, X\}$, and so $\ell(\CT_1\cap\CT_2)=\{\emptyset, X\}$. But $\ell(\CT_1)=\ell(\CT_2)=P(X)$, and so $\ell(\CT_1)\cap\ell(\CT_2)=P(X)$.  
Now clearly, 
$\ell(\CT_1\wedge\CT_2)\neq\ell(\CT_1)\wedge\ell(\CT_2).$
\end{example}

\begin{lemma}\label{417}
	Let $X$ be a topological space with base $\CB_0$ and   subbase $\mathcal S_0$ for $\CO X$. Then:
	
	(a) $\CB=\{U\cap A: U\in\CB_0, A^c\in\CO X\}$ is a base for $\ell(\CT)$.
	
	(b) $\mathcal S=\{U\cap A: U\in\mathcal S_0, A^c\in\CO X\}$ is a subbase for $\ell(\CT)$.
\end{lemma}
\begin{proof}
	It is clear.
\end{proof}

\begin{definition}[Product Topology]
	Let $\{(X_i, \CT_i)\}_{i \in I}$ be a family of topological spaces. The \textit{product topology} (or Tychonoff product) on the Cartesian product $X = \prod_{i \in I} X_i$ is the smallest topology for which all the canonical projections
	\[
	\pi_i: X \to X_i, \quad \pi_i((x_j)_{j \in I}) = x_i
	\]
	are continuous. This topology is denoted by $\Pi_{i \in I}\CT_i$ and is generated by the subbase consisting of all sets of the form $\pi_i^{-1}(U_i)$, where $U_i \in \CT_i$ and $i \in I$. The resulting topological space is denoted by $\prod_{i \in I}(X_i, \CT_i)$, or for short by the symbol $\prod_{i \in I}X_i$. Also, the topology based on the family $\{\prod_{i\in I}U_i:~U_i\in\CT_i\}$ is called box product topology and is denoted by $B\Pi_{i \in I}\CT_i$.
\end{definition}

\begin{proposition}
	Let $(X_i,\CT_i)$ be a topological space for $i\in I$. 
	
	(a) $\Pi_{i\in I}\ell(\CT_i)\sub\ell(\Pi_{i\in I}\CT_i)$ and equality generally fails. 
	
	(b) $\ell(B\Pi_{i\in I}\CT_i)=B\Pi_{i\in I}\ell(\CT_i)$. 
	
	(c) $\ell(\Pi_{i=1}^n\CT_i)=\Pi_{i=1}^n\ell(\CT_i)$. 
\end{proposition}
\begin{proof}
	(a). Suppose that $G=\prod_{i\in F}B_i\times\prod_{i\in I\setminus F}X_i\in\Pi_{i\in I}\ell(\CT_i)$, where $F$ is a finite subset of $I$ and $B_i=W_i\cap A_i$, $W_i$ is open and $A_i$ is closed in $X_i$, for any $i\in F$. Accordingly, $$G=(\prod_{i\in F}W_i\times\prod_{i\in I\setminus F}X_i)\cap(\prod_{i\in F}A_i\times\prod_{i\in I\setminus F}X_i).$$ This shows that $G\in\ell(\Pi_{i\in I}\CT_i)$. Thus, $\Pi_{i\in I}\ell(\CT_i)\sub\ell(\Pi_{i\in I}\CT_i)$. For the counterexample, assume that $I$ is an infinite set and $(X_i,\CT_i)$ is a $T_1$-space with more than one point for each $i\in I$. Then $\ell(\Pi_{i\in I}\CT_i)$ is a discrete topology whereas $\Pi_{i\in I}\ell(\CT_i)$ is never discrete.
	
	(b). Obviously, $B\Pi_{i\in I}\ell(\CT_i)\sub\ell(B\Pi_{i\in I}\CT_i)$. Conversely, suppose that $H$ is a basic element of $\ell(B\Pi_{i\in I}\CT_i)$. Then, by Lemma \ref{417},  $H=U\cap A$, where $U=\prod_{i\in I}U_i$, $U_i\in\CT_i$ for each $i\in I$, and $A$ is closed with respect to $B\Pi_{i\in I}\CT_i$. We must  show that $H$ is an open subset in $B\Pi_{i\in I}\ell(\CT_i)$. To see this, let $a\in H$. Clearly, $G=\prod_{i\in I}U_i\cap\overline{\{a_i\}}$ is open in $\Pi_{i\in I}\ell(\CT_i)$ and $a\in G\sub U$. Hence, it is enough to show that $G\sub A$. To see this, we can write:
	$$G=\prod_{i\in I}U_i\cap\overline{\{a_i\}}\sub\prod_{i\in I}\overline{\{a_i\}}=\ov{\prod_{i\in I}\{a_i\}}=\ov{\{a\}}\sub\ov{A}=A.$$
	
	(c). Follows from (b).
\end{proof}\\

We now show that the chain 
$$\CT,\ell(\CT),\ell^2(\CT),\cdots,\ell^n(\CT),\cdots$$
stabilizes by the second iteration for any topology $\CT$.

\begin{lemma}\label{410}
	Let $(X,\CT)$ be a topological space. Then the following statements hold.
	
	(a) $R_\CT(a)=R_{\ell(\CT)}(a)$ for every $a\in X$.
	
	(b) If $X$ is  zero-dimensional, then $R_\CT(a)$ is  closed in $(X,\CT)$ for every $a\in X$.
\end{lemma}
\begin{proof}
	(a). It is clear to see that $\CO_\CT(a)=\CO_\CT(b)$ if and only if $\CO_{\ell(\CT)}(a)=\CO_{\ell(\CT)}(b)$. By this fact, we are done.
	
	(b). Suppose $b\notin R_\CT(a)$. Then, $\CO_\CT(a)\neq\CO_\CT(b)$. Since $X$ is zero-dimensional, there exists a clopen $U\in\CT$ such that $b\in U$ and $a\in U^c$. Then $U\cap R_\CT(a)=\tohi$, so $R_\CT(a)$ is closed in $(X,\CT)$.
\end{proof}

\begin{proposition}\label{411}
	If $(X,\CT)$ is zero-dimensional, then $(X,\ell(\CT))$ is locally indiscrete.
\end{proposition}
\begin{proof}	
By part (h) of Proposition \ref{21}, it suffices to show that $R_{\ell(\CT)}(a)\in\ell(\CT)$ for every $a\in X$. By part (b) of Lemma \ref{410}, $R_{\ell(\CT)}(a)=R_\CT(a)$. Since $(X,\CT)$ is  zero-dimensional, part (b) of Lemma \ref{410} implies $R_\CT(a)$ is closed in $(X,\CT)$, hence locally closed, so $R_{\ell(\CT)}(a)\in\ell(\CT)$.
\end{proof}\\

Considering the part (a) of Example \ref{312}, we see that $(X,\CT)$ is not zero-dimensional and $(X,\ell(\CT))$ is locally indiscrete. Hence, the converse of the above proposition is not  true in general.
\begin{lemma}\label{412}
	Let $(X,\CT)$ be a topological space and $a\in X$. If $B$ is  locally closed, then $R_\CT(a)\cap B\neq\tohi$ if and only if $R_\CT(a)\sub B$.
\end{lemma}
\begin{proof}
	It is easy to see that for every $U\in\CT$, we have $U\cap R_\CT(a)\neq\tohi$ if and only if $R_\CT(a)\sub U$. Thus, for every $V\in\CT$, we have $V^c\cap R_\CT(a)\neq\tohi$ if and only if $R_\CT(a)\sub V^c$. Now, suppose that $B=U\cap V^c$ is a locally closed subset of $X$, where $U,V\in\CT$. Clearly, we can write:
	$$R_\CT(a)\cap B\neq\tohi~~\LRTA~~R_\CT(a)\cap U\neq\tohi~,~R_\CT(a)\cap V^c\neq\tohi$$
	$$\LRTA~~R_\CT(a)\sub U~,~R_\CT(a)\sub V^c~~\LRTA~~R_\CT(a)\sub U\cap V^c=B.$$
\end{proof}

\begin{proposition}\label{413}
	Let $(X,\CT)$ be a topological  space. 
	
	(a) $\CT=\ell(\CT)$ if and only if $X$ is  locally indiscrete.
	
	(b) $\CT\neq\ell(\CT)=\ell^2(\CT)$ if and only if $X$ is not locally indiscrete and $R_\CT(a)$ is locally closed for every $a\in X$.

	(c) $\ell(\CT)\neq\ell^2(\CT)=\ell^3(\CT)$ if and only if $R_\CT(a)$ is not locally closed for some $a\in X$.

	(d) $\ell^2(\CT)=\ell^3(\CT)$ always holds. 
\end{proposition}
\begin{proof}
	(a). This assertion is exactly the same as part (a) of Remark \ref{24}.
	
	(b $\RTA$). Since $\CT\neq\ell(\CT)$, by part (a), it follows that $(X,\CT)$ is not locally indiscrete. Now, suppose that $a\in X$. Since $\ell(\CT)=\ell^2(\CT)$, it follows that $\ell(\CT)$ is a locally indiscrete space and so $R_{\ell(\CT)}(a)\in\ell(T)$. Thus, by part (a) of Lemma \ref{410}, $R_\CT(a)=R_{\ell(\CT)}(a)=\bcup_{i\in I}B_i$, where $B_i$ is a locally closed subset of $X$. Hence, by Lemma \ref{412}, there exists $j\in I$ such that $R_\CT(a)\sub B_j$. Therefore, $B_j\sub R_\CT(a)\sub B_j$ and so $R_\CT(a)=B_j$ is a locally closed subset of $X$.
	
	(b $\LTA$). Since $(X,\CT)$ is not locally indiscrete, by part (a), it follows that $\CT\neq\ell(\CT)$. Now, suppose that $a$ is an arbitrary element of $X$. By part (a) of Lemma \ref{410},  $R_{\ell(\CT)}(a)=R_\CT(a)$. Hence, $R_{\ell(\CT)}(a)\in\ell(\CT)$. Consequently, by part (h) of Proposition \ref{21}, $(X,\ell(\CT))$ is a locally indiscrete space and so $\ell(\CT)=\ell^2(\CT)$.
	
	(c). By (b), $\ell(\CT)\neq\ell^2(\CT)$ if and only if $R_\CT(a)$ is not locally closed for some $a\in X$. Thus, it suffices to show that $\ell^2(\CT)=\ell^3(\CT)$. To see this, we know that $(X,\ell(\CT))$ is a zero-dimensional space and so, by Proposition \ref{411}, $(X,\ell^2(\CT))$ is locally indiscrete space, consequently, by part (a), $\ell^2(\CT)=\ell^3(\CT)$.
	
	(d). By part (a) and Propositions \ref{49} and \ref{411}, it is obvious.
\end{proof}

\vspace{4mm}\noindent{\bf Acknowledgements}\\
The authors are indebted to the referees for reading the article carefully and giving useful comments. Also the second author is grateful to the Research Council of Shahid Chamran University of Ahvaz financial support (GN:SCU.MM401.648).

{\small
	
	\noindent{\bf Ali Rezaei Aliabad}\\
	\noindent Professor of Mathematics\\
	\noindent Department of Mathematics, Faculty of Mathematical Sciences and Computer, Shahid Chamran University of Ahvaz, Ahvaz, Iran\\
	\noindent E-mail: aliabady\_r@scu.ac.ir\\

	\noindent{\bf Rostam Mohamadian}\\
	\noindent Professor of Mathematics\\
	\noindent Department of Mathematics, Faculty of Mathematical Sciences and Computer, Shahid Chamran University of Ahvaz, Ahvaz, Iran\\
	\noindent E-mail: mohamadian\_r@scu.ac.ir\\
	
	\noindent{\bf Saheb Taram}\\
	\noindent Ph.D. Student in Mathematics\\
	\noindent Department of Mathematics, Faculty of Mathematical Sciences and Computer, Shahid Chamran University of Ahvaz, Ahvaz, Iran\\
	\noindent E-mail: scutaram@gmail.com}\\

\end{document}